\documentclass[11pt]{amsart}
\usepackage[T1]{fontenc}
\usepackage[utf8]{inputenc}
\usepackage{amsmath,amssymb,amsthm,mathtools}
\usepackage[a4paper,margin=29mm]{geometry}
\usepackage{booktabs,array}
\usepackage{listings}
\usepackage{needspace}
\usepackage[expansion=false]{microtype}
\usepackage[hidelinks]{hyperref}
\usepackage{xcolor}
\newtheorem{theorem}{Theorem}[section]
\newtheorem{proposition}[theorem]{Proposition}
\newtheorem{lemma}[theorem]{Lemma}
\newtheorem{corollary}[theorem]{Corollary}
\theoremstyle{remark}
\newtheorem{remark}[theorem]{Remark}
\numberwithin{equation}{section}

\title[Sylow incidences and Gheri's conjecture]
{Sylow incidences and a counterexample to Gheri's conjecture}
\author{Pietro Gheri}
\address{Liceo Artistico di Porta Romana e Sesto Fiorentino,
Piazzale di Porta Romana 9, 50125  Firenze, Italy}
\email{gheri.p@artisticofirenze.edu.it}
\author{Francesco Fumagalli}
\address{Dipartimento di Matematica e Informatica ``Ulisse Dini'',
Universit\`a degli Studi di Firenze, Viale Morgagni 67/A,
50134 Firenze, Italy}
\email{francesco.fumagalli@unifi.it}
\author{Pablo Spiga}
\address{Dipartimento di Matematica e Applicazioni,
Universit\`a degli Studi di Milano-Bicocca, Via Cozzi 55,
20125 Milano, Italy}
\email{pablo.spiga@unimib.it}
\date{5 October 2026}

\begin{document}
\begin{abstract}
For a finite group $G$ and a prime $p$, let $n_p(G)$ be the number of
Sylow $p$-subgroups of $G$, and let $\lambda_G(x)$ be the number of
these subgroups containing $x$. We prove that
\[
 \prod_{x\in P}\lambda_G(x)\leq n_p(G)^{|P|/p},
 \qquad P\in\operatorname{Syl}_p(G),
\]
whenever $G$ is an almost simple group with
alternating or sporadic socle. Consequently, the number of
$p$-elements of any such group is at least $|P|n_p(G)^{1-1/p}$.
This lower bound was conjectured by Gheri for all finite groups.
We also give an explicit counterexample: the simple group
$\mathrm{PSU}_5(4)$ violates the original conjecture at $p=5$,
not merely the stronger geometric-mean inequality. Thus the bound
holds for the alternating and sporadic socle families but fails
in general.
\end{abstract}
\maketitle
\enlargethispage{2pt}

\section{Introduction}
Let $G$ be a finite group and let $p$ be a prime. Write
$\operatorname{Syl}_p(G)$ for the set of Sylow $p$-subgroups of $G$ and
$n_p(G)=|\operatorname{Syl}_p(G)|$. Following Gheri~\cite{Gheri}, put
\[
 \mathfrak U_p(G)=\bigcup_{P\in\operatorname{Syl}_p(G)}P.
\]
Thus $\mathfrak U_p(G)$ is the set of elements of $p$-power order,
including the identity. A theorem of Frobenius implies that
$|P|$ divides $|\mathfrak U_p(G)|$, where
$P\in\operatorname{Syl}_p(G)$; see~\cite[Section~1]{Gheri}.
The positive integer
\[
 \rho_p(G)=\frac{|\mathfrak U_p(G)|}{|P|}
\]
is called the \emph{$p$-Frobenius ratio}.

Gheri~\cite[Conjecture~A]{Gheri} proposed the bound
\begin{equation}\label{eq:FR}
 \rho_p(G)\geq n_p(G)^{1-1/p},
\end{equation}
and proved it for $p$-solvable groups~\cite[Theorem~A]{Gheri}.
His work also brought attention to a stronger inequality involving
Sylow incidences. For $x\in\mathfrak U_p(G)$, define
\[
 \lambda_G(x)=
 \bigl|\{R\in\operatorname{Syl}_p(G):x\in R\}\bigr|.
\]
The \emph{geometric-mean inequality} is
\begin{equation}\label{eq:GM}
 \prod_{x\in P}\lambda_G(x)\leq n_p(G)^{|P|/p},
 \qquad P\in\operatorname{Syl}_p(G).
\end{equation}
The choice of $P$ does not matter, since Sylow subgroups are conjugate
and the function $\lambda_G$ is constant on conjugacy classes.
The counting identity
\[
 \rho_p(G)=\frac{n_p(G)}{|P|}
              \sum_{x\in P}\frac1{\lambda_G(x)},
\]
which follows also from~\cite[Lemma~2.3 and Theorem~2.2(a)]{Gheri},
together with the arithmetic--geometric mean inequality shows that
\eqref{eq:GM} implies~\eqref{eq:FR}. We give a direct counting proof
in Lemma~\ref{lem:FR}.

Recall that a finite group is \emph{almost simple} if
$T\leq G\leq\operatorname{Aut}(T)$ for some nonabelian simple group
$T$, which is then the socle of $G$.
Gheri's reduction theorem~\cite[Theorem~B]{Gheri} states that
\eqref{eq:GM} holds for every finite group if and only if it holds
for every finite almost simple group. It is important that this
reduction concerns~\eqref{eq:GM}, rather than an equivalence for the
original bound~\eqref{eq:FR}.

In this paper we establish~\eqref{eq:GM}  for all almost simple groups with alternating or sporadic socle.
We also show that $\mathrm{PSU}_5(4)$ violates~\eqref{eq:FR} at
$p=5$. Thus Gheri's original conjecture is false, even for a
nonabelian simple group, and the stronger inequality~\eqref{eq:GM}
is false for the same group and prime. The counterexample shows
that a restriction on the socle is necessary in the following result.

\begin{theorem}\label{thm:main}
Let $G$ be an almost simple group with alternating or sporadic socle. Then, for every prime $p$ and every
$P\in\operatorname{Syl}_p(G)$, we have $\prod_{x\in P}\lambda_G(x)\leq n_p(G)^{|P|/p}$.
\end{theorem}

\begin{corollary}\label{cor:FR}
Under the hypotheses of Theorem~$\ref{thm:main}$, we have
$\rho_p(G)\geq n_p(G)^{1-1/p}$, for every prime $p$.
\end{corollary}

Section~\ref{sec:prelim} records some basic identities. The symmetric and alternating cases are proved in
Sections~\ref{sec:symmetric} and~\ref{sec:alternating}, respectively.
In Section~\ref{sec:sporadic} we deal with almost simple groups
with sporadic socle. Finally, Section~\ref{sec:counterexample}
proves that $\mathrm{PSU}_5(4)$ is a counterexample to~\eqref{eq:FR}
at $p=5$. 

\section{Incidence identities}\label{sec:prelim}
All groups are finite, and all logarithms are natural.
We write $S_n=\operatorname{Sym}(n)$ and
$A_n=\operatorname{Alt}(n)$. For $H\leq G$, the normalizer and
centralizer of $H$ in $G$ are denoted by ${\bf N}_G(H)$ and ${\bf C}_G(H)$.
The conjugacy class of $x\in G$ is denoted by $x^G$.
For a positive integer $m$, we write
\[
 v_p(m)=\max\{e\geq0:p^e\mid m\},
 \qquad (m)_p=p^{v_p(m)}.
\]
When dealing with Gheri's conjecture, the case $p\nmid|G|$ is immediate, since then
$P=1$ and $n_p(G)=\lambda_G(1)=1$.
We may therefore assume $p\mid|G|$ whenever this is needed.

\begin{lemma}\label{lem:centralizer}
Let $P\in\operatorname{Syl}_p(G)$ and let $x\in P$. Then
\begin{equation}\label{eq:incidence}
 \lambda_G(x)=
 \frac{|x^G\cap P|\,|{\bf C}_G(x)|}{|{\bf N}_G(P)|}
 \leq\frac{|{\bf C}_G(x)|}{|{\bf N}_G(P):P|}.
\end{equation}
In particular, the condition
\begin{equation}\label{eq:centralizer-criterion}
 \frac1{|P|}\sum_{x\in P}\log|{\bf C}_G(x)|
 \leq \frac1p\log|G:P|
       +\left(1-\frac1p\right)\log|{\bf N}_G(P):P|
\end{equation}
implies~\eqref{eq:GM}. The same conclusion holds if $|{\bf N}_G(P):P|$ on the right-hand side is replaced by any real number $L$ satisfying $0 < L \le|{\bf N}_G(P):P|$.
\end{lemma}
\begin{proof}
Count the pairs $(y,R)$ with $R\in\operatorname{Syl}_p(G)$ and
$y\in x^G\cap R$. Counting first by $y$ and then by $R$ gives
\[
 |x^G|\lambda_G(x)=n_p(G)|x^G\cap P|.
\]
Since $|x^G|=|G|/|{\bf C}_G(x)|$ and
$n_p(G)=|G|/|{\bf N}_G(P)|$, this proves the equality
in~\eqref{eq:incidence}. The inequality follows from
$|x^G\cap P|\leq|P|$.

Assume~\eqref{eq:centralizer-criterion}. Taking logarithms in
\eqref{eq:incidence} and summing over $P$ gives
\begin{align*}
 \frac1{|P|}\sum_{x\in P}\log\lambda_G(x)
 &\leq\frac1{|P|}\sum_{x\in P}\log|{\bf C}_G(x)|
       -\log|{\bf N}_G(P):P|\\
 &\leq\frac1p\log|G:P|
       +\left(1-\frac1p\right)\log|{\bf N}_G(P):P|
       -\log|{\bf N}_G(P):P|\\
 &=\frac1p\log\frac{|G:P|}{|{\bf N}_G(P):P|}
  =\frac1p\log n_p(G).
\end{align*}
Exponentiating proves~\eqref{eq:GM}. For the last assertion,
replacing $|{\bf N}_G(P):P|$ by a smaller positive number can only
decrease the right-hand side of~\eqref{eq:centralizer-criterion},
because the logarithm is increasing and $1-1/p>0$. Thus the resulting
condition is stronger. The lower bound need not be at least one.
\end{proof}

\begin{lemma}\label{lem:FR}
For $P\in\operatorname{Syl}_p(G)$, we have
\begin{equation}\label{eq:reciprocal-incidences}
 \rho_p(G)=\frac{n_p(G)}{|P|}
                \sum_{x\in P}\frac1{\lambda_G(x)}
 \geq\frac{n_p(G)}{
         \left(\prod_{x\in P}\lambda_G(x)\right)^{1/|P|}}.
\end{equation}
Consequently, \eqref{eq:GM} implies~\eqref{eq:FR}.
\end{lemma}
\begin{proof}
In the double sum
\[
 \sum_{R\in\operatorname{Syl}_p(G)}
       \sum_{x\in R}\frac1{\lambda_G(x)},
\]
each $x\in\mathfrak U_p(G)$ occurs exactly $\lambda_G(x)$ times,
so its total contribution is one. The sum is therefore
$|\mathfrak U_p(G)|$. On the other hand, all inner sums are equal,
because the Sylow subgroups are conjugate. Hence
\[
 |\mathfrak U_p(G)|=
 n_p(G)\sum_{x\in P}\frac1{\lambda_G(x)}.
\]
Dividing by $|P|$ gives the equality in
\eqref{eq:reciprocal-incidences}. Applying the arithmetic--geometric
mean inequality to the positive numbers $1/\lambda_G(x)$ gives the
inequality there. If~\eqref{eq:GM} holds, its denominator is at most
$n_p(G)^{1/p}$, which proves~\eqref{eq:FR}.
\end{proof}

\begin{remark}\label{rem:fusion}
For the small-degree calculations it is useful to retain the exact
intersection sizes in~\eqref{eq:incidence}. Let $x_1,\ldots,x_\ell$
represent the $G$-classes of $p$-elements, and put
$a_i=|x_i^G\cap P|$. Since these intersections partition
$P$, we have $\sum_i a_i=|P|$, and~\eqref{eq:incidence} gives
\[
 \frac1{|P|}\sum_{x\in P}\log\lambda_G(x)
 =\sum_i\frac{a_i}{|P|}\log|{\bf C}_G(x_i)|
   -\log|{\bf N}_G(P):P|
   +\sum_i\frac{a_i}{|P|}\log\frac{a_i}{|P|}.
\]
Here $0<a_i/|P|\leq1$, so every term in the last sum is nonpositive.
Discarding this sum can weaken the estimate considerably.
\end{remark}

\begin{lemma}\label{lem:easy}
The geometric-mean inequality~\eqref{eq:GM} holds if $P$ is cyclic,
or if any two distinct Sylow $p$-subgroups of $G$ have trivial
intersection.
\end{lemma}
\begin{proof}
We may assume $P\neq1$. If $P$ is cyclic, each generator of $P$
belongs to no other Sylow subgroup. The $|P|/p$ nongenerators have
incidence numbers at most $n_p(G)$, while all generators have
incidence number one. Consequently,
\[
 \prod_{x\in P}\lambda_G(x)\leq n_p(G)^{|P|/p}.
\]
If distinct Sylow subgroups have trivial intersection, every
nonidentity element of $P$ has incidence number one. Thus the
product is $\lambda_G(1)=n_p(G)$, which is at most
$n_p(G)^{|P|/p}$ because $|P|\geq p$.
\end{proof}

\section{Symmetric groups}\label{sec:symmetric}
We prove~\eqref{eq:GM} for every symmetric group $S_n$.
The case $p>n$ is immediate, because a Sylow $p$-subgroup of $S_n$
is trivial. If $n\leq4$, then $S_n$ is solvable, and~\eqref{eq:GM}
holds by the proof of Theorem~A in~\cite{Gheri}.
Hence we may assume $n\geq5$ and $p\leq n$ in the rest of this
section.

\subsection{Degrees below the square of the prime}

\begin{proposition}\label{prop:small-degree}
The geometric-mean inequality~\eqref{eq:GM} holds for $S_n$ if $p\leq n<p^2$.
\end{proposition}

\begin{proof}
Write $n=a_0+ap$, with $0\leq a_0<p$ and $1\leq a<p$.
A Sylow $p$-subgroup $P$ of $S_n$ is generated by $a$ disjoint
$p$-cycles; in particular $|P|=p^a$.  For $x\in P$, let $b(x)$ be the
number of these $a$ orbits on which $x$ acts trivially. We have
\begin{align*}
|x^{S_n}\cap P|&=\binom{a}{b(x)}(p-1)^{a-b(x)},\\
|{\bf C}_{S_n}(x)|&=(a_0+pb(x))!\,p^{a-b(x)}(a-b(x))!,\\
|{\bf N}_{S_n}(P)|&=a_0!\,a!\,[p(p-1)]^a.
\end{align*}
For $0\leq b\leq a$, put
\[
 L(b)=\frac{(a_0+pb)!}{a_0!\,b!\,[p(p-1)]^b}.
\]
In particular, from~\eqref{eq:incidence}, we deduce that
$\lambda_{S_n}(x)=L(b(x))$.
Notice that $L(0)=1$ and, for $0\leq b<a$,
\[
 \frac{L(b+1)}{L(b)}
 =\frac1{p-1}
 \prod_{\substack{1\leq r\leq p\\ r\neq p-a_0}}
 (a_0+pb+r).
\]
Here the factor corresponding to $r=p-a_0$ is $p(b+1)$ and cancels
with the factor $p(b+1)$ coming from the denominator.  Every factor in
the displayed product increases with $b$.  Hence the successive
quotients $L(b+1)/L(b)$ increase with $b$, and therefore the function
$b\mapsto\log L(b)$ is convex on $\{0,1,\ldots,a\}$.  Since
$\log L(0)=0$, convexity gives
\[
 \log L(b)\leq \frac ba\log L(a)
 \qquad \hbox{for every }0\leq b\leq a.
\]

We now sum this inequality over all elements of $P$.  We count the quantity
$\sum_{x\in P}b(x)$ directly.  There are $a$ distinguished $p$-orbits,
and, for each one of them, exactly $p^{a-1}$ elements of $P$ act
trivially on that orbit. Hence, by counting pairs $(x,c)$, where
$x\in P$, $c$ is a $P$-orbit of size $p$, and $x$ fixes $c$ pointwise,
we deduce
\[
 \sum_{x\in P}b(x)=a p^{a-1}.
\]
Consequently,
\begin{align*}
 \frac1{|P|}\sum_{x\in P}\log\lambda_{S_n}(x)
 &=\frac1{p^a}\sum_{x\in P}\log L(b(x))\\
 &\leq \frac{\log L(a)}{a p^a}
          \sum_{x\in P}b(x)\\
 &=\frac1p\log L(a).
\end{align*}
Finally, $L(a)=n_p(S_n)$, because an element with $b(x)=a$ is the
identity.  Thus
\[
 \frac1{|P|}\sum_{x\in P}\log\lambda_{S_n}(x)
 \leq \frac1p\log n_p(S_n),
\]
which is~\eqref{eq:GM}.
\end{proof}

\subsection{Counting cycles in a Sylow subgroup}

Write the base-$p$ expansion of $n$ as
\[
 n=\sum_{i=0}^k a_i p^i,
 \qquad 0\leq a_i<p.
\]
A Sylow $p$-subgroup $P$ of $S_n$ is the direct product of $a_i$
copies of an iterated wreath product $W_i$ acting on mutually disjoint
sets of size $p^i$, for $i=0,1,\ldots, k$.  We take $W_0=1$ in degree one and, recursively,
\[
 W_i=W_{i-1}\wr C_p=W_{i-1}^p\rtimes C_p,
\]
where $C_p$ is the cyclic group of order $p$.
The recurrence $|W_i|=p|W_{i-1}|^p$ gives
$|W_i|=p^{(p^i-1)/(p-1)}$. Consequently the direct product just described
has order $p^{(n-\sum_i a_i)/(p-1)}$, which equals $(n!)_p$ because
\[
 v_p(n!)=\sum_{r\geq1}\left\lfloor\frac{n}{p^r}\right\rfloor
         =\frac{n-\sum_i a_i}{p-1}.
\]
This also verifies directly that it is a Sylow subgroup.
The Sylow order and normalizer index are therefore
\begin{equation}\label{eq:sym-normalizer}
 |P|=p^{(n-\sum_i a_i)/(p-1)},
 \qquad
 |{\bf N}_{S_n}(P):P|
 =\left(\prod_i a_i!\right)(p-1)^{\sum_i i a_i}.
\end{equation}
Indeed, for a prime power degree the normalizer formula follows from
Szechtman's theorem~\cite[Theorem, p.~723]{Szechtman}.  For general $n$, a normalizer
permutes, independently for each $i$, the $a_i$ Sylow orbits of size
$p^i$; this supplies the factors $a_i!$ and proves the displayed
formula.

For $x\in P$, let $m_j(x)$ be the number of cycles of length $p^j$ in
$x$; thus $m_0(x)$ is the number of fixed points of $x$.  Put
\begin{equation}\label{eq:cx}
 c(x)=\sum_{j\geq0}m_j(x).
\end{equation}
We shall need the following elementary cycle count. All the sums
below are finite sums over the indicated groups.

\begin{lemma}\label{lem:cycle-counts}
For every $j\geq0$,
\begin{equation}\label{eq:cycle-counts}
 \frac1{|P|}\sum_{x\in P}m_j(x)
 =\left(\frac{p-1}{p}\right)^j\sum_{i\geq j}a_i\binom ij.
\end{equation}
In particular,
\[
 \frac1{|P|}\sum_{x\in P}c(x)=\sum_i a_i\left(2-\frac1p\right)^i.
\]
\end{lemma}

\begin{proof}
We first perform the count inside one factor $W_i$.  Put
\[
 A_{i,j}=\frac1{|W_i|}\sum_{x\in W_i}m_j(x),
\]
and set $A_{i,-1}=0$.  We claim that
\begin{equation}\label{eq:wreath-cycle-recurrence}
 A_{i,j}=A_{i-1,j}+\frac{p-1}{p}A_{i-1,j-1}.
\end{equation}
To see this, write an element of
$W_i=W_{i-1}^p\rtimes\langle\sigma\rangle$ in the form
\[
 (g_1,\ldots,g_p)\sigma^r,
 \qquad \hbox{with }0\leq r<p,
\]
where $\sigma$ cyclically permutes the $p$ blocks.

First take $r=0$.  The element preserves the $p$ blocks, and hence
\[
 m_j((g_1,\ldots,g_p))
 =m_j(g_1)+\cdots+m_j(g_p).
\]
Summing over all $p$-tuples gives
\[
\sum_{g\in (W_{i-1})^p}m_j(g)= 
 p|W_{i-1}|^{p-1}\sum_{g\in W_{i-1}}m_j(g).
\]
Now take $r\neq0$.  Since $p$ is prime, $\sigma^r$ is again a
$p$-cycle on the blocks. Fix this value of $r$ and one of the blocks.
After $p$ applications of $(g_1,\ldots,g_p)\sigma^r$, a point returns
to that block. The induced permutation on the block is a product of
the $p$ base permutations, each occurring once, in an order determined
by $\sigma^r$. For this fixed $r$, relabel the base coordinates in
the order in which they occur in the product, so that the product is
$g_1g_2\cdots g_p$. This relabelling is a bijection on the set of
base tuples and does not change the count.

For $j\geq1$, a cycle of length $p^{j-1}$ of this product gives
one cycle of length $p^j$ of the wreath product element. Indeed, a
point returns to its starting block only after a multiple of $p$
steps, and it returns to itself after exactly $p\cdot p^{j-1}$
steps. Conversely, every cycle of the wreath product element meets
the chosen block and arises in this way.

For every prescribed $h\in W_{i-1}$, there are exactly
$|W_{i-1}|^{p-1}$ tuples satisfying $g_1g_2\cdots g_p=h$: choose
$g_1,\ldots,g_{p-1}$ arbitrarily, and then
$g_p=(g_1\cdots g_{p-1})^{-1}h$ is determined. Thus every nonzero
value of $r$ gives the same total contribution. Since there are
$p-1$ such values, the total contribution of these elements to the
number of $p^j$-cycles is
\[
\sum_{g\in W_i\setminus(W_{i-1})^p}m_j(g)= 
 (p-1)|W_{i-1}|^{p-1}
 \sum_{h\in W_{i-1}}m_{j-1}(h).
\]
For $j=0$ this second contribution is zero.  Since
\[
 |W_i|=p|W_{i-1}|^p,
\]
dividing the two contributions above by $|W_i|$ proves~\eqref{eq:wreath-cycle-recurrence}.

Now $A_{0,0}=1$ and $A_{0,j}=0$ for $j>0$.  Repeated use of~\eqref{eq:wreath-cycle-recurrence} gives
\[
 A_{i,j}=\binom ij\left(\frac{p-1}{p}\right)^j.
\]
Finally, in the general case the cycle numbers add over the mutually disjoint Sylow
orbits.  Therefore
\[
 \frac1{|P|}\sum_{x\in P}m_j(x)
 =\sum_{i\geq j}a_iA_{i,j}
 =\left(\frac{p-1}{p}\right)^j\sum_{i\geq j}a_i\binom ij,
\]
which proves~\eqref{eq:cycle-counts}.  Summing over $j$ and using the
binomial theorem gives
\begin{align*}
 \frac1{|P|}\sum_{x\in P}c(x)
 &=\sum_i a_i\sum_{j=0}^i\binom ij\left(\frac{p-1}{p}\right)^j\\
 &=\sum_i a_i\left(1+\frac{p-1}{p}\right)^i
  =\sum_i a_i\left(2-\frac1p\right)^i.
\end{align*}
\end{proof}

By Lemma~\ref{lem:centralizer}, to prove the geometric-mean inequality~\eqref{eq:GM} for $S_n$, it is enough to prove
\begin{equation}\label{eq:sym-sufficient}
 \frac1{|P|}\sum_{x\in P}\log|{\bf C}_{S_n}(x)|
 \leq
 \frac{\log(n!)-\log|P|}{p}
 +\frac{p-1}{p}\log|{\bf N}_{S_n}(P):P|.
\end{equation}

The following counting test will be used for the remaining finite ranges
in both the symmetric and alternating cases. We state the common
argument once; the counts are always taken over the Sylow subgroup
of the group under consideration.

\begin{lemma}\label{lem:uniform-symmetric-finite-test}
Let $G=S_n$ or $A_n$, let $p$ be a prime dividing $|G|$, and let
$R\in\operatorname{Syl}_p(G)$. In the case $G=A_n$, assume that
$p=2$. For $x\in R$, let $m_j(x)$ be the number of cycles of length
$p^j$ in $x$, and let $c(x)=\sum_jm_j(x)$, including fixed points.
Put
\[
 b_r=|\{x\in R:c(x)=r\}|,
 \qquad
 d_{j,r}=|\{x\in R:m_j(x)=r\}|.
\]
Then the geometric-mean inequality~\eqref{eq:GM} holds for $G$ at
$p$ provided that
\begin{equation}\label{eq:uniform-permutation-integer-test}
 \left(\prod_{r:b_r>0}b_r^{b_r}\right)
 \left(\prod_{j,r}\bigl(p^{jr}r!\bigr)^{d_{j,r}}\right)
 \leq
 (n!)^{|R|/p}
 \bigl(|S_n:G|\,|{\bf N}_G(R)|\bigr)^{|R|-|R|/p}.
\end{equation}
Here the second product runs over $0\leq j\leq k$ and
$0\leq r\leq n$, where $p^k\leq n<p^{k+1}$.
\end{lemma}

\begin{proof}
We first record the centralizer relation that allows us to treat
the two groups together. For every $x\in R$, we have
\begin{equation}\label{eq:cycle-test-centralizer-index}
 |{\bf C}_G(x)|=\frac{|{\bf C}_{S_n}(x)|}{|S_n:G|}.
\end{equation}
This is immediate when $G=S_n$. Suppose that $G=A_n$, so $p=2$.
If $x\neq1$, at least one of its cycles has even length. That
cycle, regarded as a permutation fixing the remaining points,
is odd and commutes with $x$. If $x=1$, any transposition is an
odd permutation in ${\bf C}_{S_n}(x)$. Thus ${\bf C}_{S_n}(x)$
contains an odd permutation in either case, and its intersection
with $A_n$ has index two. This proves~\eqref{eq:cycle-test-centralizer-index}.

Conjugate permutations have the same number of cycles. Therefore
$|x^G\cap R|\leq b_{c(x)}$ for every $x\in R$. Applying the
incidence formula~\eqref{eq:incidence} and then
\eqref{eq:cycle-test-centralizer-index}, we obtain
\[
 \lambda_G(x)
 =\frac{|x^G\cap R|\,|{\bf C}_G(x)|}{|{\bf N}_G(R)|}
 \leq\frac{b_{c(x)}\,|{\bf C}_{S_n}(x)|}
              {|S_n:G|\,|{\bf N}_G(R)|}.
\]
We now multiply this inequality over $R$. Exactly $b_r$ elements
have $r$ cycles, so the factor $b_r$ occurs $b_r$ times. Hence
\[
 \prod_{x\in R}b_{c(x)}=\prod_{r:b_r>0}b_r^{b_r}.
\]
For the centralizer factors, the usual cycle decomposition gives
\[
 |{\bf C}_{S_n}(x)|=\prod_{j=0}^k p^{j m_j(x)}m_j(x)!.
\]
Indeed, a commuting permutation may permute the $m_j(x)$ cycles of
each given length and independently rotate each such cycle. 
For each fixed $j$, exactly $d_{j,r}$ elements of $R$ have
$m_j(x)=r$. Reordering the finite products therefore gives
\[
 \prod_{x\in R}|{\bf C}_{S_n}(x)|
 =\prod_{j=0}^k\prod_{r=0}^n
                   \bigl(p^{jr}r!\bigr)^{d_{j,r}}.
\]
The terms with $r=0$ contribute one, since $0!=1$.
Combining these two identities, we obtain
\[
 \prod_{x\in R}\lambda_G(x)
 \leq
 \frac{\displaystyle
       \left(\prod_{r:b_r>0}b_r^{b_r}\right)
       \left(\prod_{j,r}\bigl(p^{jr}r!\bigr)^{d_{j,r}}\right)}
      {\bigl(|S_n:G|\,|{\bf N}_G(R)|\bigr)^{|R|}}.
\]
If~\eqref{eq:uniform-permutation-integer-test} holds, this yields
\begin{align*}
 \prod_{x\in R}\lambda_G(x)
 &\leq\left(\frac{n!}{|S_n:G|\,|{\bf N}_G(R)|}\right)^{|R|/p}\\
 &=\left(\frac{|G|}{|{\bf N}_G(R)|}\right)^{|R|/p}
  =n_p(G)^{|R|/p},
\end{align*}
where the first equality uses $n!=|S_n:G|\,|G|$.
This proves~\eqref{eq:GM}.
\end{proof}

For the symmetric group we take $G=S_n$ and $R=P$ in
Lemma~\ref{lem:uniform-symmetric-finite-test}. Since $|S_n:G|=1$,
its sufficient condition becomes
\begin{equation}\label{eq:uniform-symmetric-integer-test}
 \left(\prod_{r:b_r>0}b_r^{b_r}\right)
 \left(\prod_{j,r}\bigl(p^{jr}r!\bigr)^{d_{j,r}}\right)
 \leq
 (n!)^{|P|/p}
 |{\bf N}_{S_n}(P)|^{|P|-|P|/p}.
\end{equation}
In this formula and throughout the rest of
Section~\ref{sec:symmetric}, the integers $b_r$ and $d_{j,r}$
are therefore counted over $P$.

\subsection{A general estimate}

Assume $n\geq p^2$ and write
\[
 n=a_0+pa_1+p^2u,
 \qquad \hbox{with } 0\leq a_0,a_1<p,
 \hbox{ and } u\geq1.
\]
Put
\[
 B=p-\left(2-\frac1p\right)^2,
 \qquad
 h=1+\frac{\log p}{p-1}.
\]
For an element $x\in P$ with cycle numbers $m_j=m_j(x)$ we have
\begin{equation}\label{eq:sym-centralizer}
 |{\bf C}_{S_n}(x)|=\prod_{j=0}^{k}p^{jm_j}m_j!.
\end{equation}
Every element of $P$ fixes the $a_0$ singleton Sylow orbits, so
$m_0\geq a_0$.  Also $p^jm_j\leq n$ for every $j$.  Hence
\[
 \frac{m_0!}{a_0!}\leq n^{m_0-a_0},
 \qquad
 p^{jm_j}m_j!\leq(p^jm_j)^{m_j}\leq n^{m_j}
 \quad\hbox{for every }1\leq j\leq k.
\]
The factors with $m_j=0$ contribute one and may be omitted.
Therefore, for every $x\in P$, from the inequalities above and from the definition of $c(x)$ in~\eqref{eq:cx}, we get
\begin{equation}\label{eq:today}
 \log\frac{|{\bf C}_{S_n}(x)|}{a_0!}
 \leq(c(x)-a_0)\log n.
\end{equation}
Averaging this finite sum over $P$ and applying
Lemma~\ref{lem:cycle-counts} gives
\begin{align}\label{eq:new}
 \frac1{|P|}\sum_{x\in P}
 \log\frac{|{\bf C}_{S_n}(x)|}{a_0!}
 &\leq
 \left(\sum_i a_i\left(2-\frac1p\right)^i-a_0\right)\log n\\\nonumber
 &\leq\left(a_1\left(2-\frac1p\right)
       +u\left(2-\frac1p\right)^2\right)\log n.
\end{align}
For the last inequality, observe that
$u=\sum_{i\geq2}a_ip^{i-2}$ and $2-1/p\leq p$, so that
\[
 \left(2-\frac1p\right)^i
 \leq\left(2-\frac1p\right)^2p^{i-2}
 \qquad\text{for every }i\geq2.
\]

We next give lower bounds for the right-hand side of
\eqref{eq:sym-sufficient}. First suppose that $a_0\geq1$. Since
$\log x$ is increasing on the positive real numbers, its integral
over $[r-1,r]$, for $r\geq2$, is at most $\log r$. Summing over
$r=a_0+1,\ldots,n$, we obtain
\begin{align*}
 \log\frac{n!}{a_0!}
 &=\sum_{r=a_0+1}^n\log r
   \geq\int_{a_0}^n\log x\,dx\\
 &=n\log n-a_0\log a_0-(n-a_0)\\
 &=(n-a_0)(\log n-1)+a_0\log\frac{n}{a_0}\\
 &\geq(n-a_0)(\log n-1).
\end{align*}
If $a_0=0$, we instead integrate over $[1,n]$ and obtain
\[
 \log n!=\sum_{r=2}^n\log r
 \geq\int_1^n\log x\,dx
 =n\log n-n+1
 \geq n(\log n-1).
\]
Thus, in both cases,
\begin{equation}\label{eq:sym-factorial-lower}
 \log\frac{n!}{a_0!}\geq(n-a_0)(\log n-1).
\end{equation}

For the order of $P$, equation~\eqref{eq:sym-normalizer} gives
\[
 \log|P|=\frac{n-\sum_i a_i}{p-1}\log p
 \leq\frac{n-a_0}{p-1}\log p,
\]
because $\sum_i a_i\geq a_0$. To estimate the normalizer index,
separate the factors corresponding to $i=0$ and $i=1$
in~\eqref{eq:sym-normalizer}. This gives
\[
 \frac{|{\bf N}_{S_n}(P):P|}{a_0!}
 =a_1!\,(p-1)^{a_1}\prod_{i=2}^k\bigl(a_i!\,(p-1)^{i a_i}\bigr)
 \geq a_1!\,(p-1)^{a_1},
\]
because each factor in the product over $i\geq2$ is at least one.
Taking logarithms therefore gives
\[
 \log\frac{|{\bf N}_{S_n}(P):P|}{a_0!}
 \geq\log(a_1!)+a_1\log(p-1).
\]

We now combine the estimates, keeping track of the factor $a_0!$.
Subtract $\log(a_0!)$ from both sides of~\eqref{eq:sym-sufficient}.
Since $1/p+(p-1)/p=1$, the resulting inequality is
\begin{equation}\label{eq:sym-normalized}
 \begin{split}
 \frac1{|P|}\sum_{x\in P}\log\frac{|{\bf C}_{S_n}(x)|}{a_0!}
 \leq{}&\frac1p\left(\log\frac{n!}{a_0!}-\log|P|\right)\\
 &+\frac{p-1}{p}\log\frac{|{\bf N}_{S_n}(P):P|}{a_0!}.
 \end{split}
\end{equation}
Using~\eqref{eq:sym-factorial-lower} and the two bounds just obtained,
the right-hand side of~\eqref{eq:sym-normalized} is at least
\begin{align*}
 &\frac{n-a_0}{p}\left(\log n-1-\frac{\log p}{p-1}\right)
   +\frac{p-1}{p}\bigl(\log(a_1!)+a_1\log(p-1)\bigr)\\
 &\qquad=(a_1+pu)(\log n-h)
   +\frac{p-1}{p}\bigl(\log(a_1!)+a_1\log(p-1)\bigr),
\end{align*}
where we have used $(n-a_0)/p=a_1+pu$ and
$h=1+\log p/(p-1)$.

To prove~\eqref{eq:sym-normalized}, it is enough that the final upper
bound in~\eqref{eq:new} is at most the lower bound just obtained above. Therefore, define the difference
of these two explicit bounds (lower bound minus upper bound) by
\begin{equation}\label{eq:D}
 \begin{split}
 D={}&(a_1+pu)(\log n-h)
      -\left(a_1\left(2-\frac1p\right)
       +u\left(2-\frac1p\right)^2\right)\log n\\
     &+\frac{p-1}{p}\bigl(\log(a_1!)+a_1\log(p-1)\bigr)\\
  ={}&\left(uB-\frac{a_1(p-1)}p\right)\log n-(a_1+pu)h\\
     &+\frac{p-1}{p}\bigl(\log(a_1!)+a_1\log(p-1)\bigr).
 \end{split}
\end{equation}
Indeed, when $D\geq0$, the required comparison
follows from the explicit chain
\begin{align*}
 \frac1{|P|}\sum_{x\in P}
 \log\frac{|{\bf C}_{S_n}(x)|}{a_0!}
 &\leq
 \left(a_1\left(2-\frac1p\right)
       +u\left(2-\frac1p\right)^2\right)\log n\\
 &\leq (a_1+pu)(\log n-h)
       +\frac{p-1}{p}\bigl(\log(a_1!)+a_1\log(p-1)\bigr)\\
 &\leq \frac1p\left(\log\frac{n!}{a_0!}-\log|P|\right)
       +\frac{p-1}{p}\log\frac{|{\bf N}_{S_n}(P):P|}{a_0!}.
\end{align*}
The first inequality is~\eqref{eq:new}; the second is
exactly $D\geq0$, by~\eqref{eq:D}; and the third follows from the
lower bound proved above. The first and last expressions therefore
give~\eqref{eq:sym-normalized}, which is equivalent
to~\eqref{eq:sym-sufficient}. Lemma~\ref{lem:centralizer} then
yields~\eqref{eq:GM}.

Suppose first that $p\geq5$. Then $B>0$. In the positive term
$uB\log n$ we use $n\geq p^2u$, while in the negative term
$-\frac{a_1(p-1)}p\log n$ we use $n<p^2(u+1)$. We also use
$\log(a_1!)\geq a_1\log a_1-a_1$, with the convention $0\log0=0$.
Substituting these three bounds into~\eqref{eq:D} gives explicitly
\begin{equation}\label{eq:D-explicit-lower}
 \begin{split}
 D\geq{}&uB(2\log p+\log u)-(a_1+pu)h\\
 &-\frac{a_1(p-1)}p\bigl(2\log p+\log(u+1)\bigr)\\
 &+\frac{p-1}{p}\bigl(a_1\log a_1-a_1+a_1\log(p-1)\bigr).
 \end{split}
\end{equation}

We now keep $p$ and $u$ fixed and regard the right-hand side
of~\eqref{eq:D-explicit-lower} as a function of the real variable
$a_1\in[0,p-1]$. There is no factorial in this expression, and the
convention $0\log0=0$ makes it continuous at $a_1=0$, since
$\lim_{a_1\to0^+}a_1\log a_1=0$. For $a_1>0$, its derivative is
\begin{align*}
 &-h-\frac{p-1}{p}\bigl(2\log p+\log(u+1)\bigr)
       +\frac{p-1}{p}\bigl(\log a_1+\log(p-1)\bigr)\\
 &\qquad=\frac{p-1}{p}\log\frac{a_1(p-1)}{p^2(u+1)}-h<0.
\end{align*}
The last inequality follows from $h>0$ and
\[
 0<\frac{a_1(p-1)}{p^2(u+1)}
 \leq\frac{(p-1)^2}{2p^2}<1,
\]
where we used $a_1\leq p-1$ and $u\geq1$. Thus the right-hand side
of~\eqref{eq:D-explicit-lower} is decreasing on $[0,p-1]$, and its
smallest value occurs at $a_1=p-1$.

Substituting $a_1=p-1$ into that right-hand side therefore yields
\begin{align*}
 D\geq{}&uB(2\log p+\log u)-(pu+p-1)h\\
 &-\frac{(p-1)^2}{p}\bigl(2\log p+\log(u+1)\bigr)\\
 &+\frac{(p-1)^2}{p}\bigl(2\log(p-1)-1\bigr).
\end{align*}
Combining the last two lines, we define
\begin{align}\label{eq:F}
 F_p(u)={}&uB(2\log p+\log u)-(pu+p-1)h\\
 &+\frac{(p-1)^2}{p}
       \left(2\log\frac{p-1}{p}-\log(u+1)-1\right).
\end{align}
Thus $F_p(u)$ is exactly the value of the explicit lower bound
at $a_1=p-1$, and we have proved
\[
 D\geq F_p(u).
\]
It is consequently enough to show that $F_p(u)\geq0$.

Suppose now that $p\geq17$. We estimate separately the three terms
in the definition of $F_p(u)$. First,
\[
 B=p-4+\frac4p-\frac1{p^2}\geq p-4>0.
\]
Since $u\geq1$, we have $\log u\geq0$, and hence
\[
 uB(2\log p+\log u)\geq2u(p-4)\log p.
\]
Second, $p-1\leq(p-1)u$ gives $pu+p-1\leq(2p-1)u$.
Multiplication by $-h<0$ reverses this inequality, so
\[
 -(pu+p-1)h\geq-u(2p-1)
                 \left(1+\frac{\log p}{p-1}\right).
\]

For the third term, we use
\[
 \log\frac{p-1}{p}
 =-\log\left(1+\frac1{p-1}\right)
 \geq-\frac1{p-1}.
\]
Here we have applied $\log(1+y)\leq y$ for $y\geq0$.
Moreover, $u$ is a positive integer, and the binomial theorem gives
$2^u=(1+1)^u\geq1+u$. Taking logarithms yields
$\log(u+1)\leq u\log2$. Substituting these two bounds gives
\begin{align*}
 &\frac{(p-1)^2}{p}
       \left(2\log\frac{p-1}{p}-\log(u+1)-1\right)\\
 &\qquad\geq-\frac{2(p-1)}p
              -\frac{(p-1)^2}{p}\,u\log2
              -\frac{(p-1)^2}{p}\\
 &\qquad=-\frac{p^2-1}{p}
              -\frac{(p-1)^2}{p}\,u\log2\\
 &\qquad\geq-u\left(\frac{p^2-1}{p}
                    +\frac{(p-1)^2}{p}\log2\right).
\end{align*}

Adding the three bounds above, we obtain
\begin{align*}
 F_p(u)
 &\geq2u(p-4)\log p
      -u(2p-1)\left(1+\frac{\log p}{p-1}\right)\\
 &\qquad-u\left(\frac{p^2-1}{p}
               +\frac{(p-1)^2}{p}\log2\right).
\end{align*}
and hence
\[
 F_p(u)\geq u\left(
       \left(2p-10-\frac1{p-1}\right)\log p
       -3p-(p-1)\log2\right).
\]
Since $1/(p-1)\leq1$ and $p-1\leq p$, and both $\log p$ and
$\log2$ are positive, it follows that
\[
 F_p(u)\geq u\bigl((2p-11)\log p-p(3+\log2)\bigr).
\]
Finally, $2p-11>0$, $\log p\geq\log17>14/5$ and $\log2<7/10$.
Consequently,
\begin{align*}
 F_p(u)
 &>u\left((2p-11)\frac{14}{5}
                -p\left(3+\frac7{10}\right)\right)\\
 &=\frac{u(19p-308)}{10}
  \geq\frac{3u}{2}>0.
\end{align*}
Here $19p-308\geq15$, since $p\geq17$, and $u\geq1$.
This settles the geometric-mean inequality for every $p\geq17$.

It is an elementary computation to show that, when $p\in \{5,7,11,13\}$, the value of $F_p(u)$ in~\eqref{eq:F} is positive, except when $$(p,u)\in \{(13,1),(11,1),(7,1),(7,2),(5,1),(5,2),(5,3),(5,4),(5,5),(5,6),(5,7)\}.$$ In particular, besides these values of $(p,u)$, we have $D>0$ and hence the geometric-mean inequality holds.
 The finitely many remaining values are treated in Section~\ref{sec:new}.

It remains to obtain a similar convenient tail estimate for $p=2,3$.  Suppose
$p^k\leq n<p^{k+1}$.  Since every base-$p$ digit $a_i$ is at most
$p-1$, Lemma~\ref{lem:cycle-counts} gives
\[
 \frac1{|P|}\sum_{x\in P}c(x)
 \leq(p-1)\sum_{i=0}^k\left(2-\frac1p\right)^i
 =p\left(\left(2-\frac1p\right)^{k+1}-1\right)
 <p\left(2-\frac1p\right)^{k+1}.
\]
Also, from~\eqref{eq:today}, we deduce $|{\bf C}_{S_n}(x)|\leq n^{c(x)}$ for every $x\in P$.  Hence
\[
 \frac1{|P|}\sum_{x\in P}\log|{\bf C}_{S_n}(x)|
 \leq
 \left(\frac1{|P|}\sum_{x\in P}c(x)\right)\log n.
\]
On the other hand, using $|{\bf N}_{S_n}(P):P|\geq1$,
$\log n!\geq n\log n-n$, and
$\log|P|\leq n\log p/(p-1)$, the right-hand side of
\eqref{eq:sym-sufficient} is at least
\[
 \frac np(\log n-h).
\]
Consequently, the two elementary inequalities
\[
 \frac1{|P|}\sum_{x\in P}c(x)\leq\frac{n}{2p},
 \qquad
 \log n\geq2h,
\]
are sufficient for~\eqref{eq:sym-sufficient}.  They hold when
$(p,k)=(2,9)$ and when $(p,k)=(3,6)$, and they remain true for larger
$k$ because $2-1/p<p$.  Thus all $n\geq512$ for $p=2$, and all
$n\geq729$ for $p=3$, are settled.

Summing up, the preceding argument proves the geometric-mean inequality~\eqref{eq:GM}
for every $p\geq17$ and, for the six smaller primes, in the theoretical
ranges in the second column of Table~\ref{tab:alt-ranges}. Degrees below
$p^2$ are covered by Proposition~\ref{prop:small-degree}, and the case
$(n,p)=(4,2)$ was settled at the beginning of this section. Thus the
only pairs still to be checked are those in the third column. The
fourth column records the outcome of the computation described in Section~\ref{sec:new}:
there are no exceptions to the sufficient condition in
Lemma~\ref{lem:uniform-symmetric-finite-test} in these ranges.

\begin{table}[htbp]
\centering
\caption{The remaining symmetric-group checks.}
\label{tab:alt-ranges}
\begin{tabular}{@{}rlll@{}}
\toprule
$p$&Theoretical range&Degrees to check&
\shortstack[l]{Failures of the test in\\Lemma~\ref{lem:uniform-symmetric-finite-test}}\\
\midrule
2&$n\geq512$&$5\leq n\leq511$&none\\
3&$n\geq729$&$9\leq n\leq728$&none\\
5&$n\geq200$&$25\leq n\leq199$&none\\
7&$n\geq147$&$49\leq n\leq146$&none\\
11&$n\geq242$&$121\leq n\leq241$&none\\
13&$n\geq338$&$169\leq n\leq337$&none\\
\bottomrule
\end{tabular}
\end{table}

\subsection{A uniform counting test for the finite ranges}\label{sec:new}

We compute the integers arising in the test in Lemma~\ref{lem:uniform-symmetric-finite-test}, without having to list the
elements of $P$ or their full cycle types. Indeed, recall that $W_0=1$ acts
on one point and $W_i=W_{i-1}^p\rtimes C_p$ acts on $p^i$ points.
Introduce the one-variable polynomials
\[
 H_i(z)=\sum_{x\in W_i}z^{c(x)},
 \qquad
 H_{i,j}(z)=\sum_{x\in W_i}z^{m_j(x)}.
\]
For convenience, put $H_{i,-1}(z)=|W_i|$; also
$H_{i,j}(z)=|W_i|$ when $j>i$. The initial polynomials are
$H_0(z)=H_{0,0}(z)=z$.

Counting separately according to the top permutation in $C_p$ gives
\begin{align*}
 H_i(z)
 &=H_{i-1}(z)^p
   +(p-1)|W_{i-1}|^{p-1}H_{i-1}(z),\\
 H_{i,j}(z)
 &=H_{i-1,j}(z)^p
   +(p-1)|W_{i-1}|^{p-1}H_{i-1,j-1}(z)
   \qquad(j\geq0).
\end{align*}
In fact, an element with trivial top
permutation has the sum of the cycle counts of its $p$ base
coordinates. This gives the first terms. For each of the $p-1$
nontrivial top permutations, a prescribed product $h\in W_{i-1}$
of the base coordinates occurs for exactly $|W_{i-1}|^{p-1}$
tuples. Its cycle lengths are multiplied by $p$, but its number of
cycles is unchanged. This gives the second terms. At $j=0$ such an
element has no fixed points; the convention $H_{i-1,-1}=|W_{i-1}|$
gives the constant term $(p-1)|W_{i-1}|^p$, as required.

Now, write $n=\sum_{i=0}^k a_i p^i$, with $0\leq a_i<p$.
Since $P$ is the direct product of $a_i$ copies of $W_i$ on disjoint
sets, we have
\[
 \sum_r b_rz^r=\prod_{i=0}^kH_i(z)^{a_i},
 \qquad
 \sum_r d_{j,r}z^r=\prod_{i=0}^kH_{i,j}(z)^{a_i}.
\]
Thus all coefficients needed for the left-hand side in~\eqref{eq:uniform-symmetric-integer-test}
are obtained by multiplication and addition of one-variable
polynomials with nonnegative integer coefficients. The right-hand side
is computed explicitly using~\eqref{eq:sym-normalizer}. We have verified with the help of a computer that~\eqref{eq:uniform-symmetric-integer-test} holds true, for every prime $p$ and for every $n$ described in the first and third columns of Table~\ref{tab:alt-ranges}.

\section{Alternating groups}\label{sec:alternating}
We now prove the alternating-socle assertion of Theorem~\ref{thm:main}.
If $n\leq4$, then $A_n$ is solvable, so~\eqref{eq:GM} holds by the
proof of Theorem~A in~\cite{Gheri}.
We may therefore assume $n\geq5$.

If $p$ is odd, every $p$-subgroup of $S_n$ lies in $A_n$. Moreover, since $|S_n:A_n|=2$, the two
groups have the same Sylow $p$-subgroups. Their Sylow sets, Sylow
numbers and incidence numbers $\lambda_{S_n}(x)$ and $\lambda_{A_n}(x)$ coincide, so the result for $S_n$
proves the result for $A_n$ at every odd prime. It remains to treat
$p=2$.

Let $P\in\operatorname{Syl}_2(S_n)$ and put $Q=P\cap A_n$, where
$n\geq5$.  Then $Q\in\operatorname{Syl}_2(A_n)$ and $|Q|=|P|/2$.
By~\eqref{eq:cycle-test-centralizer-index}, with $G=A_n$ and $R=Q$,
we have $|{\bf C}_{A_n}(x)|=|{\bf C}_{S_n}(x)|/2$ for every $x\in Q$; moreover,
 $n_2(A_n)=\frac{n!}{|P|\,|{\bf N}_{A_n}(Q):Q|}$.
By Lemma~\ref{lem:centralizer}, to prove the geometric-mean inequality~\eqref{eq:GM} for $A_n$ at $p=2$, it is enough that
\[
 \frac1{|Q|}\sum_{x\in Q}\log|{\bf C}_{A_n}(x)|
 \leq\frac12\log|A_n:Q|+\frac12\log |{\bf N}_{A_n}(Q):Q|.
\]
Here $|A_n:Q|=n!/|P|$ and the left-hand side is
$|Q|^{-1}\sum_{x\in Q}\log|{\bf C}_{S_n}(x)|-\log2$.
Since $|{\bf N}_{A_n}(Q):Q|\geq1$, the following stronger estimate suffices to prove the geometric-mean inequality:
\begin{equation}\label{eq:alt-sufficient}
 \frac1{|Q|}\sum_{x\in Q}\log|{\bf C}_{S_n}(x)|
 \leq
 \frac{\log(n!)-\log|P|}{2}+\log2.
\end{equation}

\begin{lemma}\label{lem:even-total-cycles}
With the preceding notation, let $2^k\leq n<2^{k+1}$. Then
\[
 \frac1{|Q|}\sum_{x\in Q}c(x)
 =\frac1{|P|}\sum_{x\in P}c(x)
  +\begin{cases}
     2^{-k},&\text{if }n=2^k\text{ or }n=2^k+1,\\
     0,&\text{otherwise}.
   \end{cases}
\]
\end{lemma}
\begin{proof}
We first count inside $W_i$, acting on $2^i$ points. In this part
of the proof, $c(g)$ counts the cycles on these $2^i$ points only;
fixed points outside this orbit are not included. For $i\geq1$, let
\[
 e_i=\sum_{\substack{x\in W_i\\x\text{ even}}}c(x),
 \qquad
 o_i=\sum_{\substack{x\in W_i\\x\text{ odd}}}c(x).
\]
Thus $e_i$ and $o_i$ count the pairs consisting of an even or odd
element, respectively, and one of its cycles. Each $W_i$ contains
a transposition. Multiplication by this transposition interchanges
the even and odd elements bijectively, so there are $|W_i|/2$
elements of each parity. For $W_1=C_2$ in degree two, the identity
has two cycles and the transposition has one, so $e_1=2$ and $o_1=1$.

Suppose that $i\geq2$ and write
$W_i=W_{i-1}^2\rtimes\langle\sigma\rangle$, where $\sigma$
interchanges the two blocks. We count separately the elements
$(g_1,g_2)$ and $(g_1,g_2)\sigma$.

For an element $(g_1,g_2)$, the cycle count is $c(g_1)+c(g_2)$.
This element is even if the two coordinates have the same parity,
and odd if their parities differ. For every fixed $g_1$, exactly
$|W_{i-1}|/2$ choices of $g_2$ give either prescribed parity.
The same is true with the two coordinates interchanged. Thus the
contribution of the even elements of the base subgroup is
\begin{align*}
 &\sum_{\substack{g_1,g_2\in W_{i-1}\\(g_1,g_2)\text{ even}}}
              \bigl(c(g_1)+c(g_2)\bigr)\\
 &\qquad=\frac{|W_{i-1}|}{2}\sum_{g_1\in W_{i-1}}c(g_1)
          +\frac{|W_{i-1}|}{2}\sum_{g_2\in W_{i-1}}c(g_2)\\
 &\qquad=|W_{i-1}|(e_{i-1}+o_{i-1}).
\end{align*}
The identical calculation for the odd elements gives the same
quantity. These are contributions to $e_i$ and $o_i$, respectively;
we have not yet counted the elements interchanging the blocks.

Now consider $(g_1,g_2)\sigma$. The permutation $\sigma$ is even,
since it is a product of $2^{i-1}$ transpositions and $i\geq2$.
Hence $(g_1,g_2)\sigma$ has the same parity as $g_1g_2$.
As in the proof of Lemma~\ref{lem:cycle-counts}, its cycles are
obtained from the cycles of $g_1g_2$ by doubling their lengths.
Each cycle of $g_1g_2$ gives one cycle, not two, so the total
number of cycles is $c(g_1g_2)$. Each prescribed product
$g_1g_2=g$ occurs for exactly $|W_{i-1}|$ pairs: choose $g_1$
arbitrarily and then $g_2=g_1^{-1}g$. Consequently, these elements
contribute $|W_{i-1}|e_{i-1}$ to the even total and
$|W_{i-1}|o_{i-1}$ to the odd total.

Adding the two contributions gives the separate identities
\begin{align*}
 e_i&=|W_{i-1}|(e_{i-1}+o_{i-1})+|W_{i-1}|e_{i-1},\\
 o_i&=|W_{i-1}|(e_{i-1}+o_{i-1})+|W_{i-1}|o_{i-1}.
\end{align*}
Subtracting cancels the common base-subgroup contribution, and hence
\[
 e_i-o_i=|W_{i-1}|(e_{i-1}-o_{i-1}).
\]
Since $|W_i|=2|W_{i-1}|^2$, it follows that
\[
 \frac{e_i-o_i}{|W_i|}
 =\frac12\frac{e_{i-1}-o_{i-1}}{|W_{i-1}|}.
\]
Starting with $(e_1-o_1)/|W_1|=1/2$, induction gives
$(e_i-o_i)/|W_i|=2^{-i}$. Since $2e_i=(e_i+o_i)+(e_i-o_i)$,
we obtain
\begin{align*}
 \frac1{|W_i|/2}\sum_{\substack{x\in W_i\\x\text{ even}}}c(x)
 &=\frac{2e_i}{|W_i|}\\
 &=\frac{e_i+o_i}{|W_i|}+\frac{e_i-o_i}{|W_i|}\\
 &=\frac1{|W_i|}\sum_{x\in W_i}c(x)+2^{-i}.
\end{align*}

We now pass to $P$. In the binary expansion of $n$, each digit
$a_i$ is zero or one. Thus $P$ has one factor $W_i$ on each
nontrivial orbit of size $2^i$ with $a_i=1$, and at most one
singleton orbit. If there is just one nontrivial orbit, it has
size $2^k$, so $n=2^k$ or $n=2^k+1$. In this case an element
of $P$ is even precisely when its restriction to that orbit is
even. A possible singleton orbit, occurring when $n=2^k+1$,
contributes one cycle to every element of both $P$ and $Q$.
It therefore adds one to both normalized sums and does not affect
their difference. The preceding calculation with $i=k$ gives the
correction $2^{-k}$ in the statement.

Suppose instead that $P$ has at least two nontrivial orbits. Fix
one factor $W_i$ and an element $g\in W_i$. The product of the
remaining factors has order $|P|/|W_i|$ and contains an odd
permutation, supported on another nontrivial orbit. Multiplication
by this permutation pairs the even and odd choices of the remaining
coordinates. To obtain an element of $Q$ with coordinate $g$ on
$W_i$, their product must have the same parity as $g$. There are
therefore exactly
\[
 \frac{|P|}{2|W_i|}=\frac{|Q|}{|W_i|}
\]
such elements of $Q$, for each prescribed $g$.

We count only the cycles on the orbit on which $W_i$ acts.
Each $g$ contributes $c(g)$ such cycles and occurs as that coordinate
in exactly $|Q|/|W_i|$ elements of $Q$. Thus this orbit contributes
\[
 \frac1{|Q|}\frac{|Q|}{|W_i|}\sum_{g\in W_i}c(g)
 =\frac1{|W_i|}\sum_{g\in W_i}c(g)
\]
to the normalized sum over $Q$. In $P$, the coordinate $g$ occurs
$|P|/|W_i|$ times, so the contribution to the normalized sum over
$P$ is exactly the same. The total cycle count is the sum of the
cycle counts on the disjoint orbits. Adding over all nontrivial
orbits, and adding one to both sums if there is a singleton orbit,
proves the result.
\end{proof}

To complete the proof at the prime two, we first treat $n\geq512$.
We shall then use a finite counting test for $6\leq n\leq511$ and
deal with $n=5$ separately.

Write $n=\sum_{i=0}^k a_i2^i$, where $a_i\in\{0,1\}$ and $a_k=1$.
The last assertion of Lemma~\ref{lem:cycle-counts}, with $p=2$, gives
\[
 \frac1{|P|}\sum_{x\in P}c(x)
 =\sum_{i=0}^k a_i\left(\frac32\right)^i
 \leq\sum_{i=0}^k\left(\frac32\right)^i
 =2\left(\left(\frac32\right)^{k+1}-1\right).
\]
By
Lemma~\ref{lem:even-total-cycles}, the sum over $Q$, after division by
$|Q|$, exceeds the corresponding sum over $P$, after division by
$|P|$, by either zero or $2^{-k}$. Therefore
\[
 \frac1{|Q|}\sum_{x\in Q}c(x)
 \leq2\left(\left(\frac32\right)^{k+1}-1\right)+2^{-k}
 <2\left(\frac32\right)^{k+1},
\]
where the strict inequality follows from $2^{-k}<2$.

We next compare this bound with $n/4$. At $k=9$ we have
\[
 2\left(\frac32\right)^{10}
 =\frac{59049}{512}<128=\frac{2^9}{4}.
\]
If $2(3/2)^{k+1}\leq2^k/4$ holds for some $k$, then
\[
 2\left(\frac32\right)^{k+2}
 =\frac32\,2\left(\frac32\right)^{k+1}
 \leq\frac32\,\frac{2^k}{4}
 <\frac{2^{k+1}}4.
\]
Induction therefore proves this comparison for every $k\geq9$.
Since $2^k\leq n$, we obtain
\begin{equation}\label{eq:alt-cycle-tail}
 \frac1{|Q|}\sum_{x\in Q}c(x)
 <2\left(\frac32\right)^{k+1}
 \leq\frac{2^k}{4}\leq\frac n4,
\end{equation}
when $k\ge9$.
An easy computation also yields
\begin{equation}\label{eq:alt-log-tail}
 \log n\geq2(1+\log2),
\end{equation}
for $n\geq512$.

Since $a_0\in\{0,1\}$, we have $a_0!=1$. Applying
\eqref{eq:today} with $p=2$, we get
\[
 \log|{\bf C}_{S_n}(x)|
 \leq(c(x)-a_0)\log n
 \leq c(x)\log n,
\]
for every $x\in Q$.
Summing this inequality over $Q$, dividing by $|Q|$, and using
\eqref{eq:alt-cycle-tail} gives
\begin{equation}\label{eq:alt-centralizer-tail}
 \frac1{|Q|}\sum_{x\in Q}\log|{\bf C}_{S_n}(x)|
 \leq\left(\frac1{|Q|}\sum_{x\in Q}c(x)\right)\log n
 \leq\frac n4\log n.
\end{equation}

To compare this with the right-hand side of~\eqref{eq:alt-sufficient},
we use the factorial estimate from the proof of
\eqref{eq:sym-factorial-lower}, applied directly to $n!$:
\[
 \log n!=\sum_{r=2}^n\log r
 \geq\int_1^n\log y\,dy
 =n\log n-n+1
 \geq n(\log n-1).
\]
Also, the Sylow-order formula~\eqref{eq:sym-normalizer}, with $p=2$,
gives
\[
 \log|P|=\left(n-\sum_{i=0}^k a_i\right)\log2
 \leq n\log2.
\]
Subtracting the latter upper bound from the former lower bound
yields
\begin{equation}\label{eq:alt-order-lower}
 \frac{\log(n!)-\log|P|}{2}
 \geq\frac n2(\log n-1-\log2).
\end{equation}
Finally, \eqref{eq:alt-log-tail} implies
\[
 \frac n2(\log n-1-\log2)-\frac n4\log n
 =\frac n4\bigl(\log n-2(1+\log2)\bigr)\geq0.
\]
Combining this with~\eqref{eq:alt-centralizer-tail} and
\eqref{eq:alt-order-lower}, in that order, gives
\[
 \frac1{|Q|}\sum_{x\in Q}\log|{\bf C}_{S_n}(x)|
 \leq\frac n4\log n
 \leq\frac n2(\log n-1-\log2)
 \leq\frac{\log(n!)-\log|P|}{2}.
\]
This is stronger than~\eqref{eq:alt-sufficient}, because the latter
has the additional positive term $\log2$ on its right-hand side.
Thus~\eqref{eq:alt-sufficient}, and hence the geometric-mean
inequality~\eqref{eq:GM} for $A_n$, holds for every $n\geq 2^9=512$.

It remains to treat $5\leq n\leq511$. Apply
Lemma~\ref{lem:uniform-symmetric-finite-test} with $G=A_n$, $p=2$
and $R=Q$. Thus\[
 b_r=|\{x\in Q:c(x)=r\}|,
 \quad
 d_{j,r}=|\{x\in Q:m_j(x)=r\}|,\quad
 \sum_{r=0}^n b_r=|Q|,
 \quad
 \sum_{r=0}^n d_{j,r}=|Q|.
\]
Since $|S_n:A_n|=2$, the sufficient condition in
\eqref{eq:uniform-permutation-integer-test} is now
\[
 \left(\prod_{r:b_r>0}b_r^{b_r}\right)
 \left(\prod_{j=0}^k\prod_{r=0}^n
                   \bigl(2^{jr}r!\bigr)^{d_{j,r}}\right)
 \leq (n!)^{|Q|/2}\bigl(2|{\bf N}_{A_n}(Q)|\bigr)^{|Q|/2}.
\]
Recall that $2|Q|=|P|$
and $|{\bf N}_{A_n}(Q):Q|\geq1$. Consequently,
\[
 2|{\bf N}_{A_n}(Q)|
 =2|Q|\,|{\bf N}_{A_n}(Q):Q|
 =|P|\,|{\bf N}_{A_n}(Q):Q|
 \geq|P|.
\]
It follows that
\[
 (n!)^{|Q|/2}\bigl(2|{\bf N}_{A_n}(Q)|\bigr)^{|Q|/2}
 \geq(n!\,|P|)^{|Q|/2}.
\]
Therefore the following stronger condition suffices:
\begin{equation}\label{eq:uniform-alternating-integer-test}
 \left(\prod_{r:b_r>0}b_r^{b_r}\right)
 \left(\prod_{j=0}^k\prod_{r=0}^n
                   \bigl(2^{jr}r!\bigr)^{d_{j,r}}\right)
 \leq(n!\,|P|)^{|Q|/2}.
\end{equation}
Exactly as in the analogous proof for the symmetric groups we have implemented the inequality in~\eqref{eq:uniform-alternating-integer-test} in a computer and we have verified that it holds true, except when $n=5$. Finally, it is immediate to confirm the geometric-mean inequality for the alternating group $A_5$.

\subsection{The exceptional automorphisms of \texorpdfstring{$A_6$}{A6}}
When $n=6$, the group $A_6\cong\mathrm{PSL}_2(9)$ admits exceptional automorphisms and hence almost simple groups having socle $A_6$ need to be dealt with directly. The verification of the geometric-mean inequality can be easily done with a computer algebra system such as \textsc{Magma}~\cite{Magma}.

\section{Sporadic socles}\label{sec:sporadic}
We prove the geometric-mean inequality when $G$ is an almost simple group having socle a sporadic simple group $T$ with the help of a computer. 

When $T$ is not $J_4$, $Th$, $B$, $M$, for every prime divisor $p$ of the order of $G$, we have computed using~\cite{GAP} the permutation character $\pi:G\to\mathbb{C}$ of $G$ acting on the right cosets of ${\bf N}_G(P)$, where $P$ is a Sylow $p$-subgroup of $G$.  Hence the restriction
$\lambda=\pi|_P$ is exactly $\lambda_G|_P$. Therefore, in all of these cases, the veracity of Gheri's inequality can be checked directly, by computing the restriction of $\pi$ to $P$ and by computing
$$\prod_{x\in P}\lambda(x)^{\frac{1}{|P|}}$$
and by comparing this quantity with $\lambda(1)^{1/p}=|G:{\bf N}_G(P)|^{1/p}$.

For the remaining groups, $J_4$, $Th$, $B$, $M$, we were not able
to compute the permutation character $\pi$ directly, because these
groups are too large for the preceding method. However, we were able
to construct it from the character table of the group using the
GAP Character Table Library~\cite{CTblLib}. We then use its
restriction to $P$ in the same comparison.

\section{A counterexample to Gheri's conjecture}\label{sec:counterexample}
We now show that the restriction on the socle in
Theorem~\ref{thm:main} cannot be omitted.

\begin{theorem}\label{thm:counterexample}
For $G=\mathrm{PSU}_5(4)$, we have
$\rho_5(G)<n_5(G)^{4/5}$. In particular, both~\eqref{eq:FR} and
\eqref{eq:GM} fail for $G$ at $p=5$.
\end{theorem}
\begin{proof}
Let $G=\mathrm{PSU}_5(4)$ and $p=5$.
Let $P\in\operatorname{Syl}_5(G)$ and $N={\bf N}_G(P)$. The numerical data are
\begin{align*}
 |G|&=53\,443\,952\,640\,000, & |P|&=5^4=625,\\
 |N|&=2\,500, & n_5(G)&=21\,377\,581\,056,
\end{align*}
and
\[
 |\mathfrak U_5(G)|=91\,791\,130\,625.
\]
\Needspace{18\baselineskip}
These quantities can be calculated directly in GAP~\cite{GAP} using the following code. Since $|P|$ is a power of five, an element is a $5$-element if and only if its order divides $|P|$. The filter therefore selects exactly the required conjugacy classes, including the identity class.

\begin{lstlisting}[language=GAP, basicstyle=\small\ttfamily, frame=single, showstringspaces=false, breaklines=true]
G := PSU(5,4);;
P := SylowSubgroup(G,5);;
N := Normalizer(G,P);;
np := Index(G,N);;
Cl := ConjugacyClasses(G);;
Clp := Filtered(Cl,
    c -> Size(P) mod Order(Representative(c)) = 0);;
sp := Sum(Clp, c -> Size(c));;
rhop := sp / Size(P);;
Print([Size(G), Size(P), Size(N), np, sp, rhop], "\n");
Print(rhop^5 >= np^4, "\n");
\end{lstlisting}

The ratio in~\eqref{eq:FR} is therefore
\[
 \rho_5(G)=\frac{91\,791\,130\,625}{625}
          =146\,865\,809.
\]
As expected from Frobenius' theorem, this is an integer.  Both sides are positive, so it suffices to compare their fifth powers. Exact integer arithmetic gives
\begin{align*}
 \rho_5(G)^5
 &=68\,328\,755\,302\,252\,745\,178\,285\,807\,290\,640\,928\,228\,049\\
 &<208\,849\,888\,231\,491\,375\,284\,544\,257\,708\,696\,845\,418\,496\\
 &=n_5(G)^4.
\end{align*}
Consequently $\rho_5(G)<n_5(G)^{4/5}$, which disproves~\eqref{eq:FR}.
By Lemma~\ref{lem:FR}, the geometric-mean inequality~\eqref{eq:GM}
would imply~\eqref{eq:FR}. It therefore also fails for the same
group and prime.
\end{proof}

We conjecture that only finitely many almost simple groups, up to
isomorphism, fail the geometric-mean inequality~\eqref{eq:GM} at
some prime. By the prime-by-prime reduction in the proof of
Gheri's Theorem~B~\cite{Gheri}, this would imply that~\eqref{eq:FR}
holds for every finite group at all but finitely many primes. It is conceivable that $p=5$
is the only exceptional prime.

\section*{Declaration on the use of generative AI}

Generative artificial intelligence tools were used to assist in preparing the first draft of this manuscript. They were also used to obtain a general proof for the symmetric case, based on a preliminary analysis by the authors for prime power degree. All AI-generated material was subsequently reviewed, verified, and revised by the authors, who take full responsibility for the correctness and content of the paper.

\end{document}